\documentclass[11pt]{amsart}
\usepackage[margin=1.1in]{geometry}
\usepackage{amsmath,amssymb,amsthm}
\usepackage{hyperref}
\usepackage[capitalize]{cleveref}
\usepackage{tikz}

\definecolor{exrow}{HTML}{17517E}
\definecolor{excol}{HTML}{A33E17}
\definecolor{exink}{HTML}{263D50}
\definecolor{exrule}{HTML}{B9C7D2}

\newcommand{\exgrid}[3]{%
  \begin{tikzpicture}[x=15pt,y=-15pt,baseline=(current bounding box.center)]
    \node[font=\small] at (#1/2,-1.06) {$D(#2)$};
    \foreach \k in {1,...,#1}{
      \node[font=\scriptsize,color=exink] at (\k-.5,-.36) {$\k$};
      \node[font=\scriptsize,color=exink] at (-.36,\k-.5) {$\k$};
    }
    \draw[step=15pt,exrule,line width=.32pt] (0,0) grid (#1,#1);
    \edef\exlist{#3}%
    \foreach \i/\j/\a/\b in \exlist{
      \filldraw[fill=exrow!5,draw=exink,line width=.62pt]
        (\j-1,\i-1) rectangle (\j,\i);
      \node[font=\small,inner sep=0pt] at (\j-.5,\i-.5)
        {$\textcolor{exrow}{\a}\textcolor{excol}{\b}$};
    }
  \end{tikzpicture}}
\newcommand{\exwords}[2]{%
  \textcolor{exrow}{\sigma_\psi=#1}\qquad
  \textcolor{excol}{\tau_\psi=#2}}
\newcommand{\exthree}[2]{%
  \begin{array}{c}
    \exgrid{3}{u}{2/3/#1/3}\,\sqcup\,
    \exgrid{3}{v}{2/3/#2/3}\,\xrightarrow{\psi}\,
    \exgrid{3}{w}{1/3/1/3,2/3/2/3}\\[4pt]
    \exwords{#1\mid#2}{3\mid3}
  \end{array}}

\newtheorem{thm}{Theorem}
\newtheorem{lem}[thm]{Lemma}
\newtheorem{definition}[thm]{Definition}
\newtheorem{example}[thm]{Example}
\newtheorem{proposition}[thm]{Proposition}
\newtheorem{remark}[thm]{Remark}
\numberwithin{thm}{section}

\def\Schub{{\mathfrak S}}
\def\b{{\mathfrak b}}
\newcommand{\col}{{\operatorname{col}}}
\newcommand{\rk}{\operatorname{rank}}
\newcommand{\ch}{\operatorname{ch}}
\newcommand{\lex}{\mathrm{lex}}
\newcommand{\Span}{\operatorname{span}}
\newcommand{\Hom}{\operatorname{Hom}}

\newcommand{\HH}{\mathcal H}

\newcommand{\id}{\mathrm{id}}
\newcommand{\F}{{\mathbb{F}}}
\newcommand{\medwedge}{{\mathsf{\Lambda}}}

\title{A combinatorial rule for Schubert multiplication}
\author{Thomas Lam}
\email{{\href{mailto:tfylam@umich.edu}{tfylam@umich.edu}}}
\address{Department of Mathematics, University of Michigan, Ann Arbor, MI.}

\begin{document}
\begin{abstract}
We give a combinatorial counting rule for multiplication structure constants of Schubert polynomials.
\end{abstract}
\maketitle
\section{The rule}\label{sec:rule}
Let $\Schub_w$ denote the Schubert polynomial \cite{LS}.  It has long been an open problem (\cite[Problem~11]{Sta}, \cite[\S1.4]{Knu}) in algebraic combinatorics to give a positive combinatorial formula for the Schubert structure constants $c_{u,v}^w$ given by
$$
\Schub_u \Schub_v = \sum_w c_{u,v}^w \Schub_w.
$$
In this paper, we give such a rule.  Special cases of the multiplication that are known include \emph{separated descents} \cite{H,KZJ3} and two- and three-step flag varieties \cite{BKPT,Buch,KZJ1,KZJ2}.\footnote{As we were finalizing this work, we learnt of the preprint ``A nonnegative formula for Schubert structure constants", {\tt arXiv:2612.18835} of H.~Spink and V.~Tewari.} 

Our work is based on the Schubert modules of Kra\'skiewicz--Pragacz \cite{KP}, and the subsequent work on tensor products of these modules by Watanabe \cite{W15,W16}.  Kra\'skiewicz--Pragacz's modules $R_w$ are representations of the Borel subgroup $B \subset {\rm GL}(n)$ with character $\ch R_w = \Schub_w$ equal to the Schubert polynomial.  In \cite{W15}, Watanabe shows that 
\begin{equation}\label{eq:Wat}
c_{u,v}^w = \dim \Hom_B(R_u \otimes R_v \otimes R_{w_0w}, K_\rho)
\end{equation}
where $K_\rho$ is a one-dimensional representation of $B$ with specified weight.  We give a combinatorial generating set of this $\Hom$-space by using the $B \times B$ action on upper triangular matrices.  To extract a combinatorial basis, we show that \eqref{eq:Wat} holds working with modules over the finite field $\F_2$, and interpret $\F_2$-linear algebra combinatorially.

We now describe our rule.  Recall that the inversion diagram of a permutation $w\in S_n$ is
$$
D(w):= \{ (i,j): i < j \text{ and } w(i) > w(j)\}.
$$
Then the length $\ell(w)$ is equal to the cardinality of $D(w)$.  For $c_{u,v}^w$ to be nonzero, we have the equality $\ell(w) = \ell(u)+\ell(v)$ which we henceforth assume.  

\begin{definition}\label{def:placement}
A \emph{placement} is a bijection $\psi: D(u) \sqcup D(v) \to D(w)$ such that if $\psi((i,j)) = (a,b)$ then $a \leq i < j \leq b$.
\end{definition}

The diagram $D(w)$ is viewed as a set of boxes in the $[n] \times [n]$ square.  We use matrix coordinates.  For a placement $\psi$, we depict $\psi$ by placing $\psi((i,j))$ in the box $(i,j) \in D(u) \sqcup D(v)$.  We call this the \emph{diagram} $D(\psi)$ of the placement $\psi$.

Let $\Psi$ denote the set of placements. Each $\psi\in\Psi$ determines a
\emph{source word} $\sigma_\psi=(\sigma_\psi^{(1)},\sigma_\psi^{(2)})$
and a \emph{target word} $\tau_\psi=(\tau_\psi^{(1)},\tau_\psi^{(2)})$
in $[n]^{\ell(w)}$. In both words the first part comes from $D(u)$
and the second from $D(v)$. To form $\sigma_\psi$, read the first
coordinates in $D(\psi)$ row by row from top to bottom, sorting them
in weakly increasing order within each row. To form $\tau_\psi$, read
the second coordinates column by column from left to right, sorting
them in weakly increasing order within each column.

Let $\Sigma$ and $\mathcal T$ denote the sets of source and target words,
respectively, each ordered lexicographically. For $\sigma\in\Sigma$ and
$\tau\in\mathcal T$, define
\begin{equation}\label{eq:m}
m(\sigma,\tau):= |\{\psi \in \Psi \mid  \sigma = \sigma_\psi \text{ and } \tau = \tau_\psi\}|.
\end{equation}
For $S\subseteq\mathcal T$ and $\sigma\in\Sigma$, define
$$
 m(\sigma,S):=\sum_{\tau\in S}m(\sigma,\tau).
$$
Define the placement matrix $M:=(m(\sigma,\tau))_{\sigma\in\Sigma,\,\tau\in\mathcal T}$.

\begin{definition}
A source word $\sigma$ is \emph{odd} if there exists $S\subseteq\mathcal T$
such that $m(\sigma,S)$ is odd and $m(\sigma',S)$ is even for every
$\sigma'$ preceding $\sigma$.
\end{definition}

\begin{thm}\label{thm:main} Let $u,v,w \in S_n$.  We have
$$
c_{u,v}^w = |\{\mbox{odd source words $\sigma$}\}|.
$$
\end{thm}

In \cref{sec:grassmannian}, we exhibit, for $u,v,w$ all $k$-Grassmannian, a simple bijection between odd source words and Littlewood-Richardson tableaux.

\begin{example}
Let $u=v=132$ and $w=231$. Then $D(u) = D(v) = \{23\}$ and $D(w) = \{13,23\}$.  We write $ab$ for $(a,b)$.
In each picture below the two grids on the left form $D(\psi)$.
Each box contains the coordinates of its image in $D(w)$.
\[
  \exthree{1}{2}\quad
  \exthree{2}{1}
\]
Both placements have target word $3\mid3$. The only nonempty subset
of target words gives counts $(1,1)$ in lexicographic order.
Only $1\mid2$ is odd, so $c_{132,132}^{231}=1$.
\end{example}

\newcommand{\exfixed}{1/2/1/2,1/3/1/3,1/5/1/5,1/6/1/6,%
                       2/3/2/3,2/6/2/6,4/5/4/5,4/6/4/6,5/6/5/6}
\newcommand{\exsix}[3]{%
  \begin{array}{c}
    \exgrid{6}{u}{#1}\quad\sqcup\quad
    \exgrid{6}{v}{\exfixed}\quad\xrightarrow{\psi}\quad
    \exgrid{6}{w}{\exfixed,1/4/1/4,2/5/2/5,3/6/3/6}\\[3pt]
    \exwords{#2\mid111122445}{#3\mid233556666}
  \end{array}}
\begin{example}
Let $u=135246$, $v=531642$ and $w=642531$. Every placement fixes
$D(v)$ pointwise. Indeed, the target boxes $12,23,45,56$ force their
own preimages, and then so do $13,46$. The source box $16$ forces
its own image, and then so do $15,26$. This leaves the three boxes
$24,34,35$ of $D(u)$ to be sent to $14,25,36$.
The only restrictions are that $24$ cannot go to $36$ and $35$
cannot go to $14$. Thus there are three placements.
\[
  \exsix{2/4/1/4,3/4/2/5,3/5/3/6}{123}{456}
\]
\[
  \exsix{2/4/1/4,3/4/3/6,3/5/2/5}{123}{465}
\]
\[
  \exsix{2/4/2/5,3/4/1/4,3/5/3/6}{213}{456}
\]
Suppressing the common second parts of the words, we obtain the placement matrix
\[
 M=\begin{array}{c|cc}
   &456&465\\ \hline
  123&1&1\\
  213&1&0
 \end{array}.
\]
For $S=\{456\}$ the counts $m(\sigma,S)$ are $(1,1)$, so $123$ is odd.
For $S=\{456,465\}$ they are $(2,1)$, so $213$ is also odd.
Thus $c_{u,v}^w=2$.
\end{example}

 Order $D(u)\sqcup D(v)$ lexicographically within each diagram, with $D(u)$ first, and order $D(w)$ lexicographically.
Let $\operatorname{sgn}(\psi)$ be the sign of the bijection in these orders.
Define the \emph{signed placement matrix} $\widetilde M$ by
\[
 \widetilde M:=\big(\widetilde m(\sigma,\tau)\big)_{\sigma\in\Sigma,\,\tau\in\mathcal T},
 \qquad
 \widetilde m(\sigma,\tau):=
 \sum_{\substack{\psi\in\Psi\\ \sigma_\psi=\sigma,\ \tau_\psi=\tau}}
 \operatorname{sgn}(\psi).
\]
The following result is proved in \crefrange{sec:KP}{sec:tensor}.
\begin{thm}\label{thm:rank}
For any field $K$, we have
$$
 c_{u,v}^w = \rk_K\widetilde M.
$$
\end{thm}

\begin{proof}[Proof of \cref{thm:main}]
Observe that $\widetilde M\equiv M\pmod 2$.
Over $K=\F_2$, the indicator vector of $S$ pairs to $1$ with row $\sigma$
and to $0$ with all preceding rows precisely when $S$ witnesses $\sigma$ being odd.
Such an $S$ exists if and only if row $\sigma$ lies outside the span
of the preceding rows. Thus the number of odd source words is equal to
$\rk_{\F_2}M$.  By \cref{thm:rank}, this equals $c_{u,v}^w$.
\end{proof}

\begin{remark}
Pak \cite[Conj.~10.1]{Pak} conjectures
that the Schubert structure constants do not belong to
$\#\mathsf{P}$. Our result does not (immediately) lead to a contradiction to Pak's conjecture.
Schubert structure constants are known to belong to
$\mathsf{GapP}$; see \cite[Prop.~10.2]{Pak} and
\cite[Thm.~1.4]{PR}.
\end{remark}

\begin{remark}
Our \cref{def:placement} is related to the moves in Purbhoo's root game \cite[Section 3.2.5]{Pur}.  From a representation-theoretic perspective, whereas Purbhoo studies the adjoint action of $B$ on strictly upper-triangular matrices, our signed placement matrix $\widetilde M$ arises from considering the action of $B \times B$ on the two sides.
\end{remark}

\medskip

\noindent {\bf AI methodology.}  These results were obtained through many discussions with ChatGPT Astra throughout Fall 2026.
The text is partly AI-written and partly written by the author.  The author takes full responsibility for this work.

\medskip

\noindent {\bf Acknowledgements.}
The author was supported by the National Science Foundation under grant DMS-2348799.  We thank Allen Knutson and Sergey Fomin for helpful
comments and suggestions on an earlier version of this manuscript.

\section{Kra\'skiewicz--Pragacz modules}\label{sec:KP}
Since matrix rank is unchanged by extension of scalars,
we may and shall assume that $K$ is an infinite field
of arbitrary characteristic.  We use freely the fact that the coefficients of a
vector-valued polynomial span the same subspace as
its values on a Zariski dense subset.  

We work in $S_N$ for sufficiently large $N$.  If $u,v \in S_n$, we may take $N = 2n$. 
Let $B$ denote the group of invertible upper
triangular $N \times N$ matrices over $K$. Write $T\subset B$ for the diagonal torus. Let
\[
  E:=\bigoplus_{1 \leq i<j \leq N} K e_{ij}
\]
denote the space of strictly upper triangular matrices.
Left and right multiplication give commuting actions of $B$ on $E$
and hence on $\medwedge E = \bigoplus_k \medwedge^k E$. For a finite set $D\subseteq\{(i,j):i<j\}$, define
\[
  e_D:=\medwedge_{(i,j)\in D}e_{ij} \in \medwedge E,
\]
taking the factors in lexicographic order. Write $[e_D]$ for
extraction of the corresponding exterior coefficient.

We consider finite-dimensional $B$-submodules $L$ of tensor powers
of $\medwedge E$ for the diagonal left action. We write $L_a$ for
the weight space of the left action torus $T$ of weight $a$ and
\[
  \ch L:=\sum_a (\dim L_a)x^a
\]
for the character of $L$. Thus the weight of $e_D$ is the sequence
of row counts of $D$.

\begin{definition}[KP modules]\label{def:KP}
For a permutation $w$, the \emph{Kra\'skiewicz--Pragacz module}
(or \emph{KP module}) $R_w$ is the cyclic $B$-submodule of
$\medwedge E$ generated by $e_{D(w)}$.
\end{definition}

The character formula of Kra\'skiewicz and Pragacz \cite[Thm.~4.1, Rem.~5.3]{KP} states that
\begin{equation}\label{eq:char}
  \ch R_w=\Schub_w.
\end{equation}

\begin{remark}
See \cite[Rem.~1.6]{KP} for this realization of the KP
module in characteristic zero. In arbitrary characteristic,
the divided-power construction of \cite[Rem.~5.3]{KP}
gives the same module. Indeed, writing $F_i$ for the
standard flag,  $a_i$ for the row counts of $D(w)$, and $\Gamma^{a_i}F_i$ for divided powers,
the source $\bigotimes_i\Gamma^{a_i}F_i$ of the map $\Phi_{\mathcal I}$ in \cite{KP}
is generated as a $B$-module by $\bigotimes_i e_i^{(a_i)}$
since $K$ is infinite. This generator maps to $\pm e_{D(w)}$.
\end{remark}

\begin{definition}
For $m,n\geq 1$, let
\[
   \Hom^\col_B((\medwedge E)^{\otimes m},(\medwedge E)^{\otimes n}):=
  \operatorname{span}_K
  \left\{
    \medwedge f:
    f\in\operatorname{Hom}_B(E^{\oplus m},E^{\oplus n})
  \right\} \subseteq \Hom_B((\medwedge E)^{\otimes m},(\medwedge E)^{\otimes n}),
\]
where we use the canonical identification
$\medwedge(E^{\oplus m})\simeq(\medwedge E)^{\otimes m}$.

A \emph{column map} between $B$-submodules
$L\subseteq(\medwedge E)^{\otimes m}$ and
$N\subseteq(\medwedge E)^{\otimes n}$
is the restriction to $L$ of an element of
$\Hom^\col_B((\medwedge E)^{\otimes m},(\medwedge E)^{\otimes n})$ that sends $L$ to $N$.  We denote the space of column maps by $\Hom^\col_B(L,N)$.
\end{definition}

Column maps are equivariant for the left $B$-action and closed under composition,
tensor products, and linear combinations.
In particular, projection onto any fixed weight of the right torus
is a column map.

\begin{definition}\label{def:tests}
For a $B$-submodule $L\subseteq(\medwedge E)^{\otimes m}$ and
$t\in S_N$, a \emph{$t$-test} on $L$ is a linear functional of the form
\[
 \ell=[e_{D(t)}]\circ\Phi,\qquad \Phi\in\Hom^\col_B(L,\medwedge E).
\]
Let $\HH_t(L)\subseteq L^*$ denote the space of $t$-tests and set
$h_t(L):=\dim\HH_t(L)$.
\end{definition}

\begin{definition}
We call a $B$-submodule $L\subseteq(\medwedge E)^{\otimes m}$ \emph{sharp} if
\begin{equation}\label{eq:sharp}
  \dim L=\sum_{t\in S_N} h_t(L)\dim R_t.
\end{equation}
\end{definition}

We prove the following propositions in the next three sections, respectively.

\begin{proposition}\label[proposition]{prop:matrix}
The signed placement matrix $\widetilde M$ satisfies
\[
  \rk_K\widetilde M=h_w(R_u\otimes R_v).
\]
\end{proposition}

\begin{proposition}\label[proposition]{prop:sharp}
For every $B$-submodule  $L\subseteq(\medwedge E)^{\otimes m}$, we have
\[
  \ch L\geq\sum_t h_t(L)\Schub_t
\]
coefficientwise in the monomial basis.
Equality holds if and only if $L$ is sharp.
In particular, if $L$ is sharp, then
\[
  [\Schub_t]\ch L=h_t(L)
\]
for every $t$.
\end{proposition}

\begin{proposition}\label[proposition]{prop:tensor}
For all permutations $u,v$, the $B$-module $R_u\otimes R_v$
is sharp.
\end{proposition}

\begin{proof}[Proof of Theorem~\ref{thm:rank}]
By \eqref{eq:char} and
Propositions~\ref{prop:tensor}, \ref{prop:sharp}
and~\ref{prop:matrix}, we have
\[
  c_{u,v}^w
  =[\Schub_w]\ch(R_u\otimes R_v)
  =h_w(R_u\otimes R_v)
  =\rk_K\widetilde M. \qedhere
\]
\end{proof}

\section{Proof of Proposition~\ref{prop:matrix}}
Put $z^{(1)}:=u$ and $z^{(2)}:=v$. Let $X^{(1)},X^{(2)},Y^{(1)},Y^{(2)}$
be independent generic upper triangular $n\times n$ matrices.
For $\alpha=1,2$, let $\sigma^{(\alpha)}_{ij}$ count the occurrences of
$i$ in the part of $\sigma^{(\alpha)}$ read from row $j$ of $D(z^{(\alpha)})$.
Similarly, let $\tau^{(\alpha)}_{st}$ count the occurrences of $t$ in
the part of $\tau^{(\alpha)}$ read from column $s$. Write
\[
 X^\sigma:=\prod_{\alpha=1}^2\prod_{i\le j}
 (X^{(\alpha)}_{ij})^{\sigma^{(\alpha)}_{ij}},
 \qquad
 Y^\tau:=\prod_{\alpha=1}^2\prod_{s\le t}
 (Y^{(\alpha)}_{st})^{\tau^{(\alpha)}_{st}}.
\]
Expanding the exterior product gives
\[
\begin{aligned}
 [e_{D(w)}]\big((X^{(1)}e_{D(u)}Y^{(1)})\wedge
                       (X^{(2)}e_{D(v)}Y^{(2)})\big)
 &=\det\!\big[X^{(\alpha)}_{ij}Y^{(\alpha)}_{st}\big]_{
 (i,t)\in D(w),\;(\alpha,j,s):\,(j,s)\in D(z^{(\alpha)})}\\
 &=\sum_{\sigma\in\Sigma,\,\tau\in\mathcal T}
             \widetilde m(\sigma,\tau)X^\sigma Y^\tau .
\end{aligned}
\]
Indeed, each nonzero term of the determinant is indexed by a placement $\psi$.

Consider all monomial coefficients of the vector and the functional
\[
\begin{aligned}
 v(X)&:=X^{(1)}e_{D(u)}\otimes X^{(2)}e_{D(v)} \in R_u \otimes R_v,\\
 \lambda(Y)(f\otimes g)&:=[e_{D(w)}]\big((fY^{(1)})\wedge(gY^{(2)})\big),
 \qquad f\in R_u,\ g\in R_v.
\end{aligned}
\]
The coefficients of $v(X)$ span $R_u\otimes R_v$ by cyclicity. We claim that the coefficients of $\lambda(Y)$ span
$\HH_w(R_u\otimes R_v)$. They are $w$-tests since exterior multiplication
is induced by the $B$-map $E\oplus E\to E$ given by addition.  Every $B$-endomorphism of $E$ is right multiplication by an upper
triangular matrix, since it preserves rows by $T$-equivariance and
its action on $e_{is}$ is determined by its action on $e_{s-1,s}$
by commuting with $I+e_{i,s-1}$ for $i<s-1$.
Thus every $B$-map $E\oplus E\to E$ is of the form
$(f,g)\mapsto fY^{(1)}+gY^{(2)}$.

The matrix of pairings, with vectors indexing rows and functionals
indexing columns, therefore has rank $h_w(R_u\otimes R_v)$. By the expansion above, its only possibly
nonzero entries are
\[
 \lambda_\tau(v_\sigma)=\widetilde m(\sigma,\tau),\qquad
 v_\sigma:=[X^\sigma]v(X),\quad \lambda_\tau:=[Y^\tau]\lambda(Y).
\]
Deleting the rows and columns indexed by monomials outside the two word
sets gives $\widetilde M$ without changing the rank.

\begin{example}
Let $u=v=132546$ and $w=231645$. Then
\[
 D(u)=D(v)=\{(2,3),(4,5)\},\qquad
 D(w)=\{(1,3),(2,3),(4,5),(4,6)\}.
\]
There are four placements, with source and target words
\[
 \sigma_1=14|24,\quad \sigma_2=24|14,\qquad
 \tau_1=35|36,\quad \tau_2=36|35.
\]
For instance,
\[
 X^{\sigma_1}Y^{\tau_1}
 =X^{(1)}_{12}X^{(1)}_{44}X^{(2)}_{22}X^{(2)}_{44}
  Y^{(1)}_{33}Y^{(1)}_{55}Y^{(2)}_{33}Y^{(2)}_{56}.
\]
Expanding the determinant gives
\[
 [e_{D(w)}]\big((X^{(1)}e_{D(u)}Y^{(1)})\wedge(X^{(2)}e_{D(v)}Y^{(2)})\big)
 =-(X^{\sigma_1}-X^{\sigma_2})(Y^{\tau_1}-Y^{\tau_2}).
\]
Thus the signed placement matrix is
\[
 \widetilde M=
 \begin{array}{c|rr}
       &35|36&36|35\\ \hline
  14|24&-1&1\\
  24|14&1&-1
 \end{array}.
\]
In particular, $\widetilde M$ has rank one over every field, and
$14|24$ is the unique odd source word.
\end{example}

\section{Proof of Proposition~\ref{prop:sharp}}
Our argument is similar to the dimension argument of \cite[pp.~264--265]{W17}.

For a permutation $t$, write $a(t),b(t)$ for the row and column counts of $D(t)$. Every finitely
supported sequence of nonnegative integers is the \emph{Lehmer code} $a(t)$ of a unique permutation $t$.
Thus we can label each left weight space by a permutation, writing
$L[t]:=L_{a(t)}$.  (Note that in general we would need permutations in $S_\infty = \bigcup_N S_N$, but for the modules of interest to us we will always have $t \in S_N$.)  Order the permutations by $s\prec t$ if
$s^{-1}<_{\lex}t^{-1}$. Since column maps preserve left weights,
$h_t(L)=0$ unless $L[t]\ne0$.

Let $T_t\subseteq\medwedge E$ be the weight space of weight $b(t)$ for
the right torus $T$. It is a left $B$-submodule since the two actions commute.

\begin{lem}[follows from {\cite[proof of Prop.~6.4(1)]{W16}}]
\label{lem:first}
If $T_t[s]\neq 0$, then $t\preceq s$.  Moreover, $T_t[t]=Ke_{D(t)}$.
\end{lem}

Let $L$ be a $B$-module as in the proposition.  Let $L_{\le t}$ be the smallest $B$-submodule containing all the weight spaces $L[s]$ with
$s\preceq t$, and define $L_{<t}$ similarly. These submodules form
a finite filtration of $L$. We construct a $B$-module surjection
\begin{equation}\label{eq:layer}
 L_{\le t}/L_{<t}\ \twoheadrightarrow\ R_t^{\oplus h_t(L)}.
\end{equation}
Put $h:=h_t(L)$ and choose column maps $\Phi_1,\ldots,\Phi_h$ on $L$
whose $e_{D(t)}$-coefficients form a basis of $\HH_t(L)$.
Postcomposing with the right weight projection onto $T_t$ preserves these
coefficients, so we may take $\Phi_i\in\Hom^\col_B(L,T_t)$.

By Lemma~\ref{lem:first}, each $\Phi_i$ vanishes on $L[s]$ for $s\prec t$,
hence on $L_{<t}$ by $B$-linearity. Moreover, $\Phi_i(L[t])\subseteq K e_{D(t)}$.
The chosen tests vanish on all other weight spaces, so their restrictions
to $L[t]$ are independent. Thus the joint map $(\Phi_1,\ldots,\Phi_h)$
sends $L[t]$ onto $(K e_{D(t)})^{\oplus h}$. Its image on $L_{\le t}$
is the $B$-submodule generated by these lines, namely $R_t^{\oplus h}$.
This gives \eqref{eq:layer}.

Adding characters of the successive quotients and using \eqref{eq:char} gives
$\ch L\ge\sum_t h_t(L)\Schub_t$, which in turn implies
$\dim L\ge\sum_t h_t(L)\dim R_t$. If $L$ is sharp, we deduce that each map
\eqref{eq:layer} is an isomorphism and $\ch L=\sum_t h_t(L)\Schub_t$.  This completes the proof of \cref{prop:sharp}.

\section{Proof of Proposition~\ref{prop:tensor}}\label{sec:tensor}
Our proof follows \cite[\S\S4--5]{W17}.  For $k\ge1$, let
\[
 V_k:=\Span_K\{e_{i,k+1}:1\le i\le k\}\subset E.
\]
This is the $(k+1)$-st column of $E$, and we have $E = \bigoplus_k V_k$, viewed as a left $B$-module.
For $0\le d\le k$ the $B$-submodule $\medwedge^d V_k\subseteq\medwedge E$
has character $e_d(x_1,\ldots,x_k)$.

\begin{definition}\label{def:pieri}
Write $z\xrightarrow{k,d}t$ if there is a chain of Bruhat covers
\[
 z=y_0\lessdot y_1\lessdot\cdots\lessdot y_d=t,\qquad
 y_j=y_{j-1}(p_j\,q_j),\qquad p_j\le k<q_j,
\]
with $y_0(q_1)>y_1(q_2)>\cdots>y_{d-1}(q_d)$.
We call such a chain a \emph{Pieri chain}.
\end{definition}

The endpoints determine the Pieri chain uniquely, and the $p_j$ are
distinct. The Pieri rule states that
\[
 \Schub_z e_d(x_1,\ldots,x_k)=\sum_{z\xrightarrow{k,d}t}\Schub_t.
\]
For $p<q$ let $x_{p,q}(\lambda):=I+\lambda e_{pq}\in B$.

\begin{lem}\label{lem:move}
For $y\lessdot y(p\,q)$ with $p<q$, put $a:=y(p)$, $b:=y(q)$.
The diagram $D(y(p\,q))$ is obtained from $D(y)$ by adding $(p,q)$
and performing the following moves
\[
\begin{array}{lll}
\text{row }q\to p & (q,s)\longmapsto(p,s) & s>q,\quad a<y(s)<b,\\
\text{column }p\to q & (i,p)\longmapsto(i,q) & i<p,\quad a<y(i)<b .
\end{array}
\]
Let $r$ and $c$ be the respective numbers of moves. Define operators $P,Q$ on
$\medwedge E$ by
\[
 P f:=[\lambda^r]\big(x_{p,q}(\lambda)f\big),\qquad
 f Q:=[\mu^c]\big(f\,x_{p,q}(\mu)\big),
\]
for $f \in \medwedge E$.  Then
\[
 P e_{D(y)} Q=\pm e_{D(y(p\,q))\setminus\{(p,q)\}}.
\]
\end{lem}
\begin{proof}
The cover condition $y\lessdot y(p\,q)$ says that $a<b$ and no $p<i<q$ has $a<y(i)<b$.
Comparing inversions gives the two disjoint lists above. Every other cell of row $q$ is
blocked in row $p$, and every other cell of column $p$ is blocked in column $q$.
So the coefficient of $\lambda^r \mu^c$ occurs exactly when we shift all cells in both lists.
\end{proof}

\begin{lem}\label{lem:pieri}
For any permutation $z$ and $0\le d\le k$, the $B$-module
$R_z\otimes\medwedge^d V_k$ is sharp.
\end{lem}
\begin{proof}
Put $L:=R_z\otimes\medwedge^d V_k$. By \eqref{eq:char} and the Pieri rule,
\[
 \ch L=\sum_{z\xrightarrow{k,d}t}\Schub_t.
\]
By Proposition~\ref{prop:sharp}, it suffices to construct a nonzero
$t$-test on $L$ for each endpoint $t$.

Fix the (unique) Pieri chain $z=y_0\lessdot\cdots\lessdot y_d=t$ and let $P_j,Q_j$
be the operators of Lemma~\ref{lem:move} for its $j$-th cover.
The $P_j$ preserves every left $B$-submodule of
$\medwedge E$, and $x\mapsto xQ_j$ is a column map.
Using the distinct rows $p_1,\ldots,p_d$, define
\[
 v:=\big(P_d\cdots P_1 e_{D(z)}\big)\otimes
        \big(e_{p_1,k+1}\wedge\cdots\wedge e_{p_d,k+1}\big)\in L.
\]

Let $J$ be the set of distinct $q_j$ and put $\beta_s:=|\{j:q_j=s\}|$.
The $B$-map
\[
 \iota:V_k\longrightarrow E,\qquad e_{i,k+1}\longmapsto
             \sum_{s\in J}e_{is}
\]
extends by zero on the other columns of $E$. Let $\pi_\beta$ be the
projection onto the right $T$-weight space of weight $\beta$ in
$\medwedge^d E$. Then $\theta:=\pi_\beta\circ\medwedge^d\iota$ is a column map, and 
we obtain a column map
\[
 \Phi:L\longrightarrow\medwedge E,\qquad
 f\otimes g\longmapsto (fQ_1\cdots Q_d)\wedge \theta(g).
\]

We claim that $\Phi(v)=\pm e_{D(t)}$. On the second factor of $v$, we have
\[
 \theta\big(e_{p_1,k+1}\wedge\cdots\wedge e_{p_d,k+1}\big) = \sum e_{p_1,s_1}\wedge\cdots\wedge e_{p_d,s_d}
\]
summed over all distinct orderings $(s_1,\ldots,s_d)$ of the multiset
$\{q_1,\ldots,q_d\}$. Fix one ordering. The left and right actions
commute, and every $x_{p_j,q_j}(\lambda)$ fixes each $e_{is}$ with
$i\le k<s$ under both actions. Thus we may compute this summand
recursively by setting
\[
 u_0:=e_{D(z)},\qquad u_j:=(P_j u_{j-1} Q_j)\wedge e_{p_j,s_j}.
\]
Indeed, wedging with any of these fixed vectors commutes with taking
the indicated coefficients of the group actions.

Suppose $u_{j-1}=\pm e_{D(y_{j-1})}$ and the first $j-1$ choices were
$s_i=q_i$. By Lemma~\ref{lem:move}, $P_j u_{j-1} Q_j$ gives the wedge
for $D(y_j)$ with $(p_j,q_j)$ omitted, up to sign. If $s_j\ne q_j$,
let $r>j$ be the next index with $q_r=s_j$. Since $s_j>k$, its value
does not change before that step. Hence
\[
 y_j(s_j)=y_{r-1}(q_r)<y_{j-1}(q_j)=y_j(p_j).
\]
Thus $(p_j,s_j)$ is already present and $u_j=0$. The choice $s_j=q_j$
gives $u_j=\pm e_{D(y_j)}$. By induction only the ordering
$(q_1,\ldots,q_d)$ survives, and it occurs once even when columns repeat.
Therefore $\Phi(v)=\pm e_{D(t)}$ and $\Phi$ is a $t$-test.  This completes the proof. 
\end{proof}

\begin{lem}\label{lem:add}
Let $\pi:L\twoheadrightarrow L''$ be a surjective column map
with kernel $L'$. If $L''$ is sharp, then
\[
  h_t(L)=h_t(L')+h_t(L'')
\]
for every $t \in S_N$. In particular, $L$ is sharp if and only if
$L'$ is sharp.
\end{lem}

\begin{proof}
We claim that the sequence
\[
  0\longrightarrow\HH_t(L'')
  \xrightarrow{\pi^*}\HH_t(L)
  \xrightarrow{\mathrm{res}}\HH_t(L')
  \longrightarrow 0
\]
is exact. First observe that every $t$-test $\ell=[e_{D(t)}]\circ\Phi$
on $L$ satisfies
\begin{enumerate}
\item $\ell(L[s])=0$ for $s\ne t$,
\item $\ell(L_{<t})=0$.
\end{enumerate}
Indeed, the first assertion follows from preservation of
weights, and the second from the proof of
Proposition~\ref{prop:sharp}.

For a sharp module $L''$, these two conditions characterize
$t$-tests. Indeed, the space of linear functionals satisfying
both conditions is naturally isomorphic to
\[
  \big(L''[t]/(L''_{<t})[t]\big)^*,
\]
which has dimension $h_t(L'')$ by \eqref{eq:layer}
and $R_t[t]=K e_{D(t)}$.

Now $\pi^*$ is well-defined by closure of column maps under
composition, and injective by surjectivity of $\pi$.
Restriction is surjective since every column map $L'\to\medwedge E$
is the restriction of an ambient column map, which we can restrict to $L$.

Finally, suppose that $\ell\in\HH_t(L)$ vanishes on $L'$.
Then $\ell=\bar\ell\circ\pi$ for some $\bar\ell\in (L'')^*$.
Since $\pi$ is a surjective $B$-module homomorphism,
\[
  \pi(L[s])=L''[s],\qquad \pi(L_{<t})=L''_{<t}.
\]
Thus $\bar\ell$ satisfies both conditions above, so
$\bar\ell\in\HH_t(L'')$.
This proves exactness.

The last assertion follows from additivity of both sides
of \eqref{eq:sharp} and sharpness of $L''$.
\end{proof}

For a sharp $B$-submodule $L$ and fixed $t$, let $F_j$ be the preimage in $L_{\le t}$
of the first $j$ summands in \eqref{eq:layer}. Since that map is an isomorphism, we obtain a chain of $B$-submodules
\[
 L_{<t}=F_0\subset F_1\subset\cdots\subset F_{h_t(L)}=L_{\le t}.
\]
The $j$-th column map $\Phi_j$ used to construct \eqref{eq:layer} sends $F_j$ onto $R_t$ with kernel
$F_{j-1}$. Thus we obtain a KP filtration whose successive quotients are realized by column maps.

\begin{lem}\label{lem:append}
If $L$ is sharp then so is $L\otimes \medwedge^d V_k$.
\end{lem}
\begin{proof}
Tensor the refined filtration in the previous paragraph with $\medwedge^d V_k$. At each step we have a column map
\[
   F_j\otimes \medwedge^d V_k \twoheadrightarrow R_t\otimes \medwedge^d V_k
   \qquad\text{with kernel } F_{j-1}\otimes \medwedge^d V_k.
\]
Since $R_t\otimes \medwedge^d V_k$ is sharp by Lemma~\ref{lem:pieri}, applying Lemma~\ref{lem:add} repeatedly we deduce that $L \otimes \medwedge^d V_k$ is sharp.
\end{proof}

\begin{proof}[Proof of Proposition~\ref{prop:tensor}]
Every $R_z$ is sharp. Indeed the identity column map gives $h_z(R_z)\ge1$,
so the dimension bound of Proposition~\ref{prop:sharp} is attained.

Fix $u$ and choose $n\ge2$ with $v\in S_n$. We argue by descending induction
on $v\in S_n$ under $\prec$, following \cite[\S4]{W15}. Exterior
multiplication in increasing column order gives a $B$-module isomorphism
\[
 \bigotimes_{s=2}^n\medwedge^{b_s(v)}V_{s-1}
 \ \xrightarrow{\ \sim\ }\ T_v.
\]
This is a column map, induced by addition. Its inverse is also a column
map, induced by sending column $s$ of $E$ to the $(s-1)$st copy of $E$
and all columns beyond $n$ to zero. Applying Lemma~\ref{lem:append}
successively to $K=R_{\id}$ and to $R_u$ shows that $T_v$ and
$R_u\otimes T_v$ are sharp.

By Lemma~\ref{lem:first}, the first nonzero term of the filtration of $T_v$
is the $B$-submodule generated by $T_v[v]=K e_{D(v)}$, namely $R_v$.
All later labels $s$ satisfy $s\succ v$ and belong to $S_n$ by the
row bounds $a_i(s)\le\max(n-i,0)$.

Tensor this refined filtration with $R_u$. The later quotients $R_u\otimes R_s$ are sharp by induction. Their quotient
maps are the tensor products of $\id_{R_u}$ with the corresponding column maps. Apply Lemma~\ref{lem:add}
\emph{down} the filtration from $R_u\otimes T_v$ to $R_u\otimes R_v$.
This proves the proposition.
\end{proof}

\section{Littlewood-Richardson tableaux}\label{sec:grassmannian}

Suppose that $u,v,w\in S_n$ are $k$-Grassmannian, that is, they have no descents outside $\{k\}$.
Put $\bar i:=k+1-i$ for $i\in[k]$. Replacing each box $(i,j)$
by $(\bar i,j-k)$ identifies $D(u),D(v),D(w)$ with the Young
diagrams of partitions $\lambda,\mu,\nu$, respectively, in English
notation. Thus $\lambda$ and $u$ are related by $\lambda_r=u(\bar r)-\bar r$, and similarly for
$\mu$ and $\nu$. We call the part of a source word contributed by
a single source row a \emph{block}.

\begin{proposition}\label{prop:grassmannian-bijection}
The odd source words $\sigma$ are in bijection with the Littlewood--Richardson
tableaux $T$ of shape $\nu/\mu$ and content $\lambda$. More precisely,
if $\sigma=(\sigma^{(1)},\sigma^{(2)})$ is odd, then block $i$ of
$\sigma^{(2)}$ consists of $\mu_{\bar i}$ copies of $i$. The bijection is given by
\[
    \#\{\text{copies of $a$ in block $i$ of $\sigma^{(1)}$}\}
    =\#\{\text{entries $\bar i$ in row $\bar a$ of the tableau $T$}\}.
\]
\end{proposition}

The reading word of a tableau $T$ is obtained by reading from right to left along each row, starting with the
top row. A \emph{Littlewood--Richardson tableau} is a semistandard tableau
where in every initial segment of the reading word there are at
least as many $r$'s as $(r+1)$'s for every $r$.

\begin{example}
Let $k=5$, $\lambda=(4,3,2,1)$, $\mu=(5,3,2,1)$ and
$\nu=(7,5,4,3,2)$. Separating nonempty blocks by spaces, the odd word
\[
       \sigma =   1\;\;13\;\;224\;\;3455\mid
                  2\;\;33\;\;444\;\;55555
\]
gives the following Littlewood--Richardson tableau.
\[
 \begin{array}{ccccccc}
 \cdot&\cdot&\cdot&\cdot&\cdot&1&1\\
 \cdot&\cdot&\cdot&1&2\\
 \cdot&\cdot&1&3\\
 \cdot&2&2\\
 3&4
 \end{array}
\]
For instance, block $4$ of $\sigma^{(1)}$ is $224$, so the three
$2$'s occur in rows $4,4,2$. 
\end{example}

\begin{proof}[Proof of \cref{prop:grassmannian-bijection}]
Let $\sigma$ be an odd word and $S$ a set of target words witnessing the oddness of $\sigma$.
Temporarily drop the condition $a\le i$ on the image $(a,b)$
of $(i,j)$, retaining the condition $j\le b$. Let $\rho$ be the first source word
occurring an odd number of times among these more general placements
with target word in $S$. The omitted condition can be checked on
the source word alone, so the count for $\sigma$ is unchanged.
In particular $\rho$ exists and $\rho\leq\sigma$.

Define tableaux $P_\lambda, P_\mu, Q_\nu$ of shapes $\lambda, \mu, \nu$ as follows.
Take the word $\sigma^{(1)}$, replace $i$ by $\bar i$ everywhere, then the reverse of each block 
becomes a row of $P_\lambda$, with the last block of $\sigma$ giving the first row of $P_\lambda$, 
and so on.  Similarly define $P_\mu$.  To obtain $Q_\nu$, place as many $r$-s (resp. $r'$-s) in row $i$ of $Q_\nu$
as the number of $i$-s in row $r$ of $P_\lambda$ (resp. $P_\mu$).  Use the ordering $1'<2'<\cdots < k' < 1 <2 < \cdots k$.

\noindent {\bf Claim.} $P_\lambda, P_\mu, Q_\nu$ are all semistandard.

\smallskip

\noindent
Assuming the claim for now, in $P_\lambda$ and $P_\mu$ every entry $s$ in row $r$ therefore
satisfies $s\ge r$. This is exactly the omitted condition $a\le i$.
Thus $\rho$ still occurs an odd number of times after
restoring the condition, so $\rho=\sigma$.  The statement that $Q_\nu$ is semistandard
implies that $P_\mu$ is the superstandard tableau of shape $\mu$, that is, row $r$ contains
only the letter $r$.  This proves
the assertion about $\sigma^{(2)}$.

Deleting the primed letters from $Q_\mu$ gives a semistandard tableau $T$ of shape $\nu/\mu$.  It is a Littlewood-Richardson
tableau because $P_\lambda$ is semistandard.  The map is injective, since an entry $r$ in row $s$ recovers a
letter $\bar s$ in block $\bar r$ of $\sigma^{(1)}$.  Finally,
$\Schub_u=s_\lambda(x_1,\ldots,x_k)$, and similarly for $v,w$.
By \cref{thm:main} and the Littlewood--Richardson rule both sets
have cardinality $c_{u,v}^w=c_{\lambda,\mu}^{\nu}$, proving surjectivity.

We now return to the proof of the claim.  Select a set  
$C \subset \{(r,s) \in \{1',2',\ldots,k',1,2,\ldots,k\} \times \{1,2,\ldots,k\}\}$ of pairs $(r,s)$ satisfying 
\begin{equation}\label{eq:rs}
r_1 < r_2 \implies s_1 \geq s_2 \mbox{ for any two selected pairs } (r_1,s_1), (r_2,s_2).
\end{equation}
Mark all occurrences of these pairs in $P_\lambda,P_\mu,Q_\nu$ and let $d$ be the total number of marks. 
Let $I$ and $J$ be the projections of $C$ onto the first
and second coordinates, respectively. We claim that
\begin{equation}\label{eq:d}
 d\leq \min(\#\{\text{columns of $\lambda\sqcup\mu$ meeting
 a row in $I$}\},  \#\{\text{columns of $\nu$ meeting a row in $J$}\}).
\end{equation}
Here, columns of $\lambda$ and $\mu$ are counted separately.

To deduce \eqref{eq:d}, note that marks come in pairs: one box in $P_\lambda \cup P_\mu$ and its image in $Q_\nu$.  Let us now count 
all such marked placements $\psi$ with $\tau_\psi \in S$, allowing $\sigma_\psi$ to vary, keeping fixed the
unmarked multiplicity of each pair $(r,s)$ and the number of marks
in each row of $P_\lambda(\sigma_\psi), P_\mu(\sigma_\psi), Q_\nu(\sigma_\psi)$.  By \eqref{eq:rs}, it follows that 
among these choices $\rho$ must be the lexicographically last possible source word.
For each placement $\psi$ with word $\sigma_\psi = \rho$ the marking is unique, since we marked all or none of
the occurrences of each pair $(r,s)$. For each earlier word, the number of
markings per placement depends only on that word, and the number
of placements is even by the choice of $\rho$. Thus the total number of such marked placements is odd.

If $d > \#\{\text{columns of $\lambda\sqcup\mu$ meeting a row in $I$}\}$, take the first two
marked boxes in the first column of $\lambda\sqcup\mu$ containing at least two marked boxes and
interchange their images. This preserves the target word, the
condition $j\le b$, and all the prescribed data. It is a fixed-point-free
involution, a contradiction. The other bound is similar.  Thus \eqref{eq:d} holds.

Now take two consecutive rows of any one of $P_\lambda, P_\mu, Q_\nu$.
Select all entries $\ge h$ in the upper row and all entries $\le h$
in the lower row. These pairs satisfy \eqref{eq:rs} and column strictness (between these two rows) follows from \eqref{eq:d}.  This 
completes the proof of the claim.
\end{proof}


\begin{thebibliography}{xx}
\bibitem[BKPT]{BKPT}
A.~S. Buch, A. Kresch, K. Purbhoo, and H. Tamvakis,
\emph{The puzzle conjecture for the cohomology of two-step
flag manifolds},
J. Algebraic Combin. \textbf{44} (2016), 973--1007.

\bibitem[Buc]{Buch}
A.~S. Buch,
\emph{Mutations of puzzles and equivariant cohomology of
two-step flag varieties},
Ann. of Math. (2) \textbf{182} (2015), 173--220.

\bibitem[Hua]{H}
D.~Huang,
\emph{Schubert products for permutations with
separated descents},
Int. Math. Res. Not. IMRN
\textbf{2023} (2023), no.~20, 17461--17493.


\bibitem[Knu]{Knu}
A.~Knutson,
\emph{Schubert calculus and quiver varieties},
in \emph{Proceedings of the International Congress
of Mathematicians 2022}, Vol.~6,
EMS Press, 4582--4605.

\bibitem[KZJ26a]{KZJ1}
A. Knutson and P. Zinn-Justin,
\emph{Schubert puzzles and integrability I:
invariant trilinear forms},
Commun. Amer. Math. Soc. \textbf{6} (2026), 1--67.

\bibitem[KZJ26b ]{KZJ2}
A. Knutson and P. Zinn-Justin,
\emph{Schubert puzzles and integrability II:
multiplying motivic Segre classes},
Commun. Amer. Math. Soc. \textbf{6} (2026), 68--152.


\bibitem[KZJ26c]{KZJ3}
A.~Knutson and P.~Zinn-Justin,
\emph{Schubert puzzles and integrability III:
separated descents},
Electron. J. Combin. \textbf{33} (2026),
no.~4, Paper No.~4.39.

\bibitem[KP]{KP} W. Kra\'skiewicz and P. Pragacz,
Schubert functors and Schubert polynomials,
European J. Combin. \textbf{25} (2004), 1327--1344.

\bibitem[LS]{LS}
A.~Lascoux and M.-P.~Sch\"utzenberger,
\emph{Polyn\^omes de Schubert},
C.~R. Acad. Sci. Paris S\'er.~I Math.
\textbf{294} (1982), 447--450.

\bibitem[Pak]{Pak}
I.~Pak,
\emph{What is a combinatorial interpretation?},
in Open Problems in Algebraic Combinatorics,
Proc. Sympos. Pure Math. \textbf{110},
Amer. Math. Soc., Providence, RI, 2024, 191--260.

\bibitem[PR]{PR}
I.~Pak and C.~Robichaux,
\emph{Signed combinatorial interpretations in algebraic
combinatorics},
Algebr. Comb. \textbf{8} (2025), no.~2, 495--519.

\bibitem[Pur]{Pur}
K.~Purbhoo,
\emph{Vanishing and nonvanishing criteria in Schubert calculus},
Int. Math. Res. Not. \textbf{2006} (2006),
Art.~ID 24590, 36 pp.

\bibitem[Sta]{Sta}
R.~P.~Stanley,
\emph{Positivity problems and conjectures in algebraic
combinatorics},
in \emph{Mathematics: Frontiers and Perspectives},
Amer. Math. Soc., Providence, RI, 2000, 295--319.


\bibitem[W15]{W15}
M.~Watanabe,
\emph{Tensor product of Kra\'skiewicz--Pragacz modules},
J. Algebra \textbf{443} (2015), 422--429.

\bibitem[W16]{W16}
M.~Watanabe,
\emph{An approach towards Schubert positivities of polynomials
using Kra\'skiewicz--Pragacz modules},
European J. Combin. \textbf{58} (2016), 17--33.

\bibitem[W17]{W17}
M.~Watanabe,
\emph{Kra\'skiewicz--Pragacz modules and Pieri and dual Pieri
rules for Schubert polynomials},
J. Math. Sci. Univ. Tokyo \textbf{24} (2017), 259--270.



\end{thebibliography}
\end{document}